\documentclass[a4paper, 12pt]{amsart}
\usepackage[T1]{fontenc}
\usepackage[utf8]{inputenc}
\usepackage{lmodern}
\usepackage[english]{babel}
\usepackage{amsfonts}
\usepackage{epsfig}
\usepackage{color}
\usepackage{amsmath}
\usepackage{amsthm}
\usepackage{placeins}
\usepackage{amssymb}
\usepackage{cancel}
\usepackage{soul}
\usepackage{comment}
\usepackage{enumitem}
\usepackage{hyperref}
\usepackage{subcaption}
\usepackage{float}
\usepackage{cite}
\newcommand{\ba}{\begin{array}}
	\newcommand{\bal}{\begin{array}{l}}
		\newcommand{\be}{\begin{equation}}
			\newcommand{\beqa}{\begin{eqnarray}}
				\newcommand{\bl}{\begin{lem}}
					\newcommand{\bt}{\begin{teo}}

						\newcommand{\ea}{\end{array}}
					\newcommand{\ee}{\end{equation}}
				\newcommand{\eeqa}{\end{eqnarray}}
			\newcommand{\el}{\end{lem}}
		\newcommand{\et}{\end{teo}}

	\newcommand{\N}{\mathbb{N}}

	\newcommand{\Z}{\mathbb{Z}}

	\newtheorem{theorem}{Theorem}
	\newtheorem{proposition}{Proposition}
	\newtheorem{cor}{Corollary}
     
	\newtheorem{remark}{Remark}               
\title{Maximally superintegrable Hamiltonian systems\\  at a 1:2 resonant equilibrium}
\author[Ivan Mastev, Valery G. Romanovski]{Ivan Mastev$^{1}$, Valery G. Romanovski$^{1,2,3}$}  
\address{$^1$  Center for Applied Mathematics and Theoretical Physics, SI-2000 Maribor, Slovenia}
\address{$^2$ Faculty of Natural Science and Mathematics, University of Maribor, SI-2000 Maribor, Slovenia}
\address{$^3$ Faculty of Electrical Engineering and Computer Science, University of  Maribor, SI-2000 Maribor, Slovenia}

\begin{document}

\begin{abstract}
We present a computational method for finding systems with $n-1$
independent analytic first integrals in parametric families of
polynomial differential systems near a resonant equilibrium. 
Necessary conditions on the parameters are obtained from the
distinguished Poincar\'e--Dulac  normal form and the Hilbert basis of the monoid of
resonances. The resulting polynomial ideal is decomposed using methods
of computational algebra. Sufficiency is
proved by constructing first integrals. We apply the method to quartic
Hamiltonians with two degrees of freedom at a $(1:-1:2:-2)$ resonant
equilibrium, which corresponds to two real harmonic oscillators in
$1:2$ resonance. For a ten-parameter family of reversible Hamiltonians
we obtain a complete classification of the locally maximally
superintegrable systems: there are three families. The nontrivial systems in two of these families have polynomial first integrals and are analytically orbitally linearizable but not analytically linearizable. The systems in the third family are analytically linearizable and admit an explicit non-polynomial analytic first integral for nonzero parameter values. Finally, we study numerically how the
dynamics of the real systems changes under perturbations, from
superintegrability through approximate Liouville integrability to mixed
regular--chaotic motion, and identify a period-doubling bifurcation of the central periodic orbit.
\end{abstract}

\maketitle

\section{Introduction}\label{sec1}

Hamiltonian systems occupy an important place in the theory of dynamical systems and mathematical physics. Recall that a Hamiltonian system with $m\in \mathbb{N}$ degrees of freedom is called \emph{Liouville integrable}, or \emph{completely integrable}, if it possesses $m$ functionally independent first integrals in involution, and \emph{superintegrable} if it admits more than $m$ functionally independent first integrals. The maximal number of independent first integrals is $2m-1$, and systems possessing this number are called \emph{maximally superintegrable}. 
For a Hamiltonian system, 
$
n-1=2m-1,$ so maximal analytic superintegrability  of 
an analytic Hamiltonian vector field 
in a neighborhood of  the origin  is exactly local maximal analytic integrability  in the sense of \cite{RW}.  One of the integrals is 
$H$ itself, so for 
$m=2$, two additional functionally independent first integrals are required for superintegrability. For systems with two degrees of freedom, superintegrability immediately implies Liouville integrability. For more degrees of freedom, the corresponding
question is the Mishchenko--Fomenko conjecture (see \cite{MF78,BJ03}).

Superintegrable systems have been studied extensively, but almost
exclusively for natural Hamiltonians $H=\frac12|p|^2+V(q)$ with first
integrals polynomial in the momenta (see the review \cite{MPW}). Classical
examples are the Kepler--Coulomb problem, the isotropic oscillator and the
anisotropic oscillator with rational frequencies, whose additional
integrals are generated by resonant monomials. Systems with integrals
quadratic in the momenta, which are closely related to separation of
variables in several coordinate systems, have been classified in two and
three dimensions on conformally flat spaces \cite{KKM2,KKM3}. Systems with
integrals of higher order have also been found. A prominent example is the
family of Tremblay, Turbiner and Winternitz \cite{TTW}, which depends on a
parameter $k$ and is superintegrable for rational $k$, with integrals of
order growing with $k$. Superintegrable systems have strongly constrained
dynamics: for maximally superintegrable systems, bounded trajectories are
periodic \cite{Nekh,Fasso}.   

In contrast, much less is known about superintegrability of general
polynomial Hamiltonians, in which positions and momenta are mixed, near
an equilibrium point. To our knowledge, no systematic classification of
superintegrable systems within parametric families of this type is
available. In the present paper we consider the following problem: given
a family of polynomial systems depending on parameters, how can one
determine the parameter values for which the corresponding systems are
superintegrable? We address it for the quartic Hamiltonians near a $1:2$ resonant equilibrium, by combining
Poincar\'e--Dulac normal form theory with methods of computational
algebra. We first recall the notions and results needed in what follows.

Consider the  differential system
\begin{equation}\label{general}
    \dot x = Ax + F(x) = Ax +\sum_{j=2}^\infty F_j(x) 
\end{equation}
where $A$ is a non-zero $n \times n$ diagonal matrix with complex entries, $x \in \mathbb{C}^n$, and $$F_j(x) = (F^{(j)}_1(x), \dots, F^{(j)}_n(x))^{\top}$$ with  $F_s^{(j)} $  being homogeneous polynomials of degree $j$.  System \eqref{general} is said to be in Poincar\'e--Dulac normal form if 
$$
[A,F_j]=0, \qquad \forall \ j \geq 2. 
$$
By the Poincar\'e--Dulac theorem any analytic or formal system \eqref{general} can be brought to its Poincar\'e--Dulac normal form using a change of coordinates
\be \label{ch_h}
y = x + h(x),
\ee
where $h(x) = (h_1(x), \dots, h_n(x))^{\top}$ and each $h_k$ is a formal or analytic series whose terms have degree at least two.

However, the 
normalizing transformation may be divergent. 
Let $\lambda_1,\dots,\lambda_n$ be the eigenvalues of the linear part $A$. The spectrum is said to lie in the \emph{Poincaré domain}  if  there exists a line through the origin such that all eigenvalues are strictly on one side of this line. In particular, the convex hull of $\{\lambda_1,\dots,\lambda_n\}$ does not contain $0$. 

By the Poincar\'e--Dulac theorem, if the spectrum is  in the Poincar\'e domain (no small denominators), then there exists a convergent analytic transformation into the Poincaré--Dulac normal form.
  
Siegel \cite{Siegel1952} proved that if there exist  $C > 0$ and $ \nu > 0$ such
that for all $\alpha \in \N_0^n$ such that $|\alpha|> 1$ and for
all $k \in \{1,\ldots, n \}$  
\be \label{Sc} \left|
\sum_{i=1}^n \alpha_i \lambda_i  -\lambda_k \right| \ge C
|\alpha|^{-\nu},  \ee  then there exists a convergent
transformation of system \eqref{general} to its normal form.

A further important step in the study of convergence of normalizing transformations was made by Pliss \cite{Pliss1965}, who weakened Siegel's condition by requiring it only for non-resonant monomials $\alpha$, under an additional assumption on the normal form.

Another major contribution is due to A.~D.~Brjuno (Bruno), who obtained two conditions sufficient for the convergence of the normalizing transformation \cite{Bru}.

\medskip

{
 {\bf Bruno's Condition} $\omega$ (properties of eigenvalues): for $\omega_\ell ={\rm inf}\{| \langle\alpha, \lambda \rangle-\lambda_j|\}$ over all
           $\alpha \in \Z_+^n$ and $j\in \{1,\ldots,n\}$ for which $\langle\alpha, \lambda\rangle -\lambda_j \ne 0$ and
           $2\le |\alpha| \le 2^\ell$, it holds   $-\sum 2^{-\ell} \ln \omega_\ell < +\infty$.
}

Note that, in contrast with Siegel's condition \eqref{Sc}, Condition~$\omega$
involves only the small divisors $\langle\alpha,\lambda\rangle-\lambda_j$
that do not vanish, whereas resonances, i.e.\ zero divisors, are allowed. Moreover,
Condition~$\omega$ is a mild restriction for systems arising in
applications: it holds whenever all eigenvalues $\lambda_1,\dots,\lambda_n$
are algebraic numbers (see Remark~25 and Theorem~26 in \cite{RW}). 

The second condition is Condition $A$, which  consists of conditions $A_2$, $A_1'$ and
$A_1''$ (condition on the structure  of the normal form). Since the precise formulation of this condition is complicated we present its simplified version 
(as stated in \cite{Bruno}, Ch.~III, \S3).

{\bf Bruno's Simplified  Condition A.}
The normal form  satisfies \emph{Simplified Condition A} if it 
can be written in the special form
\be \label{changeOfCoord2}
\dot{x} = \bigl(1 + g(x)\bigr) \, A x,
\ee
where $g(x)$ is a formal scalar power series with $g(0) = 0$.

\begin{theorem}[A. D. Bruno, \cite{Bru}]
If a normal form of an  analytic system \eqref{general}
satisfies Conditions A and $\omega$,  then system \eqref{general} admits a convergent transformation to  normal form.
\end{theorem}

Let $\mathcal{X}$ denote the vector field associated with \eqref{general}, namely,
\begin{equation}\label{vectorField}
    \mathcal{X} = \sum_{k=1}^{n} \dot x_k \frac{\partial}{\partial x_k}.   
\end{equation}

Recall that a  non-constant differentiable function, or a formal power series, $\Psi$ is called a first integral of \eqref{general} if
\begin{equation}
        \mathcal{X} \Psi = \sum_{k=1}^{n} \dot x_k \frac{\partial \Psi}{\partial x_k} = 0.  
\end{equation}

Let $\Psi_1,\ldots,\Psi_k$ be analytic first integrals defined in
an open set $\Omega\subset\mathbb C^n$. These first integrals are said to be functionally independent
in $\Omega$ if their gradients
$$
\nabla \Psi_1,\ldots,\nabla \Psi_k
$$
are linearly independent over $\mathbb C$ on a subset of
full Lebesgue measure in $\Omega$. Here, Lebesgue measure on $\mathbb C^n$ is understood through the identification $\mathbb C^n\simeq\mathbb R^{2n}$. Following \cite{RW}, we say that system \eqref{general} is \emph{maximally analytically integrable} at the origin if it possesses $n-1$ functionally independent analytic first integrals defined in a neighborhood of the origin.

It follows from the results in \cite{XZ, RW, LPW} that whenever system \eqref{general} is maximally analytically integrable at the origin, it satisfies Bruno's Simplified Condition A  and there exists an analytic substitution \eqref{ch_h} that transforms \eqref{general} into \eqref{changeOfCoord2}.

According to Proposition 54 of \cite{RW}, if system \eqref{general} possesses $n-1$ functionally independent formal first integrals in a neighborhood of the origin, then it also possesses $n-1$ functionally independent analytic first integrals. Consequently, in this setting it is sufficient to look for formal first integrals. In the next section we will describe a systematic procedure for determining
the parameter values for which a polynomial system \eqref{general} admits
$n-1$ formal first integrals in a neighborhood of the origin. 

The following theorem, which is a particular case of Theorem 9 of \cite{LPW}, is one of the main ingredients of our computational approach.
\begin{theorem}\label{thmLPW}
Assume that system \eqref{general} is analytic (not necessarily in normal form) and admits $n - 1$  independent formal first integrals. Then some normal form satisfies Bruno's Simplified Condition A, and there exists a convergent normalizing transformation.
\end{theorem}
For analytic first integrals, a similar statement was obtained in \cite{XZ}. The theorem may be viewed as a higher-dimensional analogue of the Poincar\'e--Lyapunov center theorem. This motivates the computational approach described below, which is related to the method presented for the case $n=2$ in \cite{RS}.

For Hamiltonian systems, Theorem~\ref{thmLPW} should be compared with the
results on the convergence of the Birkhoff normalization. Consider an analytic
Hamiltonian system with $m$ degrees of freedom near an equilibrium, and let $q$
be its degree of resonance, i.e.\ the rank of the lattice of integer relations
among the frequencies. Ito proved that Liouville integrability implies
the existence of a convergent Birkhoff normalization in the non-resonant case
$q=0$ \cite{Ito89} and in the simple resonance case $q=1$ \cite{Ito92}.
Zung \cite{Zung} removed the restriction on $q$ and showed that every
analytically Liouville integrable Hamiltonian system near an equilibrium admits
a convergent Birkhoff normalization. Ito \cite{Ito08} also considered
superintegrable Hamiltonian systems and obtained convergence of the Birkhoff
normalization when the number of first integrals is balanced with the degree of
resonance of the equilibrium.

Our setting differs from these results in several respects. First,
Theorem~\ref{thmLPW} does not require the system to be Hamiltonian, nor the
first integrals to be in involution. It only requires $n-1$ functionally
independent formal first integrals. Second, it concerns the Poincar\'e--Dulac
normal form and a normalizing transformation that need not be symplectic. Third,
in exchange for the stronger assumption of $n-1=2m-1$ integrals, it gives
a much more restrictive normal form: by Bruno's Simplified Condition~A,
the normalized vector field is a scalar multiple $(1+g)$ of its linear part,
whereas in the Liouville integrable case the Birkhoff normal form may contain
genuinely nonlinear resonant terms. For the spectrum considered here,
$\omega=(1,2)$, the degree of resonance is $q=1$. Hence the 
systems that appear in our perturbation analysis in
Section~\ref{sec:perturbations} also admit a convergent Birkhoff normalization by
\cite{Ito92,Zung} provided they are  Liouville
integrable.

With this approach, we study a polynomial Hamiltonian system near an equilibrium point with resonance $(1:-1:2:-2)$. After imposing a suitable real structure, this spectrum corresponds to two harmonic oscillators in the $1:2$ resonance. In the general theory of dynamical systems one speaks of a $(1:-1:2:-2)$ resonant point, while in Hamiltonian terminology the same situation is usually described as a $1:2$ resonance. We use the latter terminology throughout the paper.

Let  $x=(x_1, x_2, x_3,x_4)$ and $\alpha=(\alpha_1,\alpha_2,\alpha_3,\alpha_4)$.
We will  consider the quartic Hamiltonian with $1:2$ resonance
\begin{equation}\label{Hamiltonian}
H(x)=x_1x_2+2x_3x_4
+\sum_{|\alpha|=3}a_\alpha x^\alpha
+\sum_{|\alpha|=4}b_\alpha x^\alpha,
\qquad a_\alpha,b_\alpha\in\mathbb C.
\end{equation}
The associated complex Hamiltonian system is
\begin{equation}\label{theH}
\dot{x} = \mathcal{X}_H(x)
=
\left(
\frac{\partial H}{\partial x_2},
-\frac{\partial H}{\partial x_1},
\frac{\partial H}{\partial x_4},
-\frac{\partial H}{\partial x_3}
\right)^{\top}.
\end{equation}

We first look for analytic first integrals of vector field  \eqref{theH}
and find three subfamilies of polynomial Hamiltonian systems possessing three analytic first integrals. 

We then pass to real systems. Note that the linear part of \eqref{theH}, that is 
\begin{equation*}
    \dot x_1=x_1,\ \dot x_2=-x_2,\ \dot x_3=2x_3,\ \dot x_4=-2x_4,
\end{equation*}
has real
eigenvalues, so the real subspace defined by $x_2=\overline{x_1}$ and $x_4=\overline{x_3}$ is not invariant under the original complex flow. We therefore first
rescale time, $t=i\tau$. In the new time \eqref{theH} becomes
\begin{equation}\label{theHi}
\frac{dx_1}{d\tau}=i\frac{\partial H}{\partial x_2},\quad
\frac{dx_2}{d\tau}=-i\frac{\partial H}{\partial x_1},\quad
\frac{dx_3}{d\tau}=i\frac{\partial H}{\partial x_4},\quad
\frac{dx_4}{d\tau}=-i\frac{\partial H}{\partial x_3}.
\end{equation}
Its linear part has eigenvalues $\pm i,\pm 2i$, and
the subspace defined by $x_2=\overline{x}_1$ and
$x_4=\overline{x}_3$ is invariant under the flow of
\eqref{theHi} provided that
\begin{equation}\label{realcond}
\begin{aligned}
a_{\alpha_2\alpha_1\alpha_4\alpha_3}
&=\overline{a_{\alpha_1\alpha_2\alpha_3\alpha_4}}
\quad\text{for all } |\alpha|=3,\\
b_{\alpha_2\alpha_1\alpha_4\alpha_3}
&=\overline{b_{\alpha_1\alpha_2\alpha_3\alpha_4}}
\quad\text{for all } |\alpha|=4.
\end{aligned}
\end{equation}
i.e. $H$ takes real values on the real subspace. Under these conditions we
introduce the coordinates
\begin{equation}\label{chgofcoords}
\begin{aligned}
x_1&=\frac{p_1+i q_1}{\sqrt2}, & x_2&=\frac{p_1-i q_1}{\sqrt2},\\
x_3&=\frac{p_2+i q_2}{\sqrt2}, & x_4&=\frac{p_2-i q_2}{\sqrt2},
\end{aligned}
\end{equation}
with $p_k,q_k\in\mathbb R$, and the real Hamiltonian  $K(q,p)=H(x(q,p))$ 
with\[K=\tfrac12\,(p_1^2+q_1^2)+(p_2^2+q_2^2)+\text{h.o.t.}
\]
 whose quadratic part corresponds to two
harmonic oscillators with frequencies $1$ and $2$, that is, in the
$1:2$ resonance. Since the change of time  $t=i\tau$ does not change  first integrals,
all integrability properties established for \eqref{theH} carry over to
the real system.

Finally, we investigate the dynamics of the resulting real Hamiltonian families under perturbations that destroy superintegrability. In particular, we discuss the possible transition
$$
\text{superintegrability}
\longrightarrow
\text{complete Liouville integrability}
\longrightarrow
\text{chaotic dynamics}
$$
and illustrate how such a transition may occur under perturbations of these Hamiltonian systems.

\section{Computational approach}\label{sec2}

In this section we describe a computational procedure for detecting
locally integrable systems in parameter-dependent families of polynomial
differential systems. The method uses the relation between first
integrals of the linearized system and distinguished Poincar\'e--Dulac
normal forms. In this way, the search for integrable systems is reduced
to an algebraic problem in the parameter space.

Let
\be \label{linA}
\dot x=Ax,
\qquad
x\in\mathbb C^{n},
\ee
be the linearization of system \eqref{general}, where
$A=\operatorname{diag}(\lambda_1,\ldots,\lambda_{n})$ and
$\lambda=(\lambda_1,\dots,\lambda_n)\neq 0$.
For $\alpha\in\mathbb Z^{n}$ we write
\[
\langle \alpha,\lambda\rangle=\alpha_1\lambda_1+\cdots+\alpha_n\lambda_n,
\qquad
|\alpha|=\alpha_1+\cdots+\alpha_n,
\]
and $e_1,\dots,e_n$ denote the standard unit vectors.
For $\alpha\in\mathbb N_0^n$ with $|\alpha|\ge2$ the vector
monomial $x^\alpha e_k$ is called \emph{resonant} if
$\langle\alpha,\lambda\rangle=\lambda_k$.

Denote
\[
M_\lambda^+=\left\{ Q\in \mathbb N_0^n:\ \langle Q,\lambda\rangle=0\right\}.
\]
The set $M_\lambda^+$ is a finitely generated additive monoid. Its minimal generating set is its Hilbert basis.
For $Q=(q_1,\dots,q_n)\in\mathbb N_0^n$ we have
\[
\sum_{j=1}^n \lambda_j x_j\frac{\partial x^Q}{\partial x_j}
=\langle Q,\lambda\rangle\,x^Q ,
\]
so the linear vector field maps every monomial to a multiple of itself.
Consequently, a formal series is a first integral of \eqref{linA} if and only
if every monomial occurring in it with nonzero coefficient is of the form
$x^Q$ with $Q\in M_\lambda^+$. In particular, $M_\lambda^+$ describes all
polynomial and formal first integrals of the linearized system \cite{LPW,Walcher}.

Let $R_\lambda\subset\mathbb Z^n$ be the $\mathbb Z$-submodule generated by
$M_\lambda^+$. Since $R_\lambda$ is contained in
$\{\alpha\in\mathbb Z^n:\langle\alpha,\lambda\rangle=0\}$ and $\lambda\ne0$,
we have $\operatorname{rank}R_\lambda\le n-1$. By \cite{Walcher}, system
\eqref{linA} has $n-1$ functionally independent formal first integrals if
and only if $\operatorname{rank}R_\lambda=n-1$.
For $\lambda=(1,-1,2,-2)$ the Hilbert basis of $M_\lambda^+$ is
\[
(1,1,0,0),\quad (0,0,1,1),\quad (2,0,0,1),\quad (0,2,1,0),
\]
corresponding to the monomials $x_1x_2$, $x_3x_4$, $x_1^2x_4$, $x_2^2x_3$.
These vectors satisfy one linear relation, so $\operatorname{rank}R_\lambda=3=n-1$.

By the Poincar\'e--Dulac theorem \cite{Poincare,Dulac1912}, an analytic
system \eqref{general} can be transformed by a near-identity formal change
of coordinates
\be\label{chNF}
x=y+\varphi(y),\qquad \varphi(y)=\sum_{k\ge2}\varphi_k(y),
\ee
with $\varphi_k$ homogeneous of degree $k$, into a \emph{normal form}
\begin{equation}\label{PoincareDulacNF}
\dot y_j=\lambda_j y_j+G_j(y),\qquad
G_j(y)=\sum_{\substack{\alpha\in\mathbb N_0^n,\ |\alpha|\ge2\\
\langle\alpha,\lambda\rangle=\lambda_j}} g_{j,\alpha}\,y^\alpha,
\qquad j \in \{1,\dots,n\},
\end{equation}
that is, $G=(G_1,\dots,G_n)^\top$ contains only resonant monomials.
The transformation \eqref{chNF} is called a \emph{formal normalization}, and
systems \eqref{general} and \eqref{PoincareDulacNF} are then said to be
formally equivalent. If the series in \eqref{chNF} converges, the
transformation is called an \emph{analytic normalization}, and the two systems
are analytically equivalent. If every $\varphi_k$ contains only non-resonant
vector monomials, the transformation is called the \emph{distinguished
normalization}, and the corresponding normal form, which is uniquely
determined, is called the \emph{distinguished normal form}.


The following proposition is a consequence of
\cite[Propositions~65--67 and~74]{RW}.

\begin{proposition}\label{prop1}
System \eqref{general} admits $n-1$ functionally independent
local analytic first integrals if and only if $\operatorname{rank}R_\lambda=n-1$
and the system admits a Poincar\'e--Dulac normal form which possesses $n-1$
functionally independent monomial first integrals.
\end{proposition}

Suppose now that we are given a family of polynomial differential systems
\eqref{general} depending polynomially on parameters $a=(a_1,\dots,a_s)$:
\begin{equation}\label{general2}
\dot x = Ax + F(x,a) = Ax +\sum_{k=2}^{d} F_k(x,a),
\end{equation}
where $F_k$ are homogeneous vector polynomials of degree $k$ in $x$ whose
coefficients are polynomials in $a$. The coefficients of the distinguished
normal form are computed recursively, degree by degree, and at each step
one divides only by the nonzero constants
$\langle\alpha,\lambda\rangle-\lambda_j$. Hence the coefficients
$g_{j,\alpha}=g_{j,\alpha}(a)$ of the distinguished normal form of
\eqref{general2} are polynomials in $a$.

Let $\mathcal{X}_G$ denote the vector field of \eqref{PoincareDulacNF}, and let
$Q=(q_1,\dots,q_n)\in M_\lambda^+$. Since $\langle Q,\lambda\rangle=0$,
\begin{equation}\label{LieQ0}
\mathcal{X}_G(y^Q)=\langle Q,\lambda\rangle y^Q+\sum_{j=1}^n q_j\,y^{Q-e_j}G_j(y)
=\sum_{j=1}^n\ \sum_{\alpha}q_j\,g_{j,\alpha}(a)\,y^{Q+\alpha-e_j}.
\end{equation}
Here $y^{Q-e_j}$ is a monomial whenever $q_j\neq0$. Terms with $q_j=0$ do not
occur. To collect terms with the same exponent, put $P=\alpha-e_j$.
Then $\langle P,\lambda\rangle=0$ and $|P|\ge1$, and $P$ has at most one
component equal to $-1$ (namely the $j$th one, if $\alpha_j=0$). Let
\[
\mathcal P=\bigl\{P\in\mathbb Z^n:\ \langle P,\lambda\rangle=0,\ |P|\ge1,\
P+e_j\in\mathbb N_0^n \text{ for some } j\bigr\},
\]
and for $P\in\mathcal P$ define the coefficient vector
\[
g_P(a)=\bigl(g_{1,P+e_1}(a),\dots,g_{n,P+e_n}(a)\bigr),
\qquad g_{j,P+e_j}:=0 \ \text{ if } P+e_j\notin\mathbb N_0^n .
\]
Note that whenever $P+e_j\in\mathbb N_0^n$, the monomial $y^{P+e_j}e_j$ is
resonant. With this notation, \eqref{LieQ0} becomes
\begin{equation}\label{LieQ}
\mathcal{X}_G(y^Q)=\sum_{P\in\mathcal P}\langle Q,g_P(a)\rangle\,y^{Q+P},
\qquad
\langle Q,g_P(a)\rangle=\sum_{j=1}^n q_j\,g_{j,P+e_j}(a).
\end{equation}
The exponents $Q+P$ are pairwise distinct for distinct $P$, so $y^Q$ is a
first integral of \eqref{PoincareDulacNF} if and only if
$\langle Q,g_P(a)\rangle=0$ for all $P\in\mathcal P$. Moreover, the
homogeneous part of degree $|Q|+k-1$ of $\mathcal{X}_G(y^Q)$ depends only on $G_k$,
that is, on the coefficients $g_P$ with $|P|=k-1$. Hence, for every
$N\ge2$, the conditions with $|P|\le N-1$ involve only the normal form
truncated through degree $N$.

For example, for $\lambda=(1,-1,2,-2)$ and $Q\in\{(1,1,0,0),(0,0,1,1),(2,0,0,1)\}$,
the conditions read
\[
g_{1,P+e_1}+g_{2,P+e_2}=0,\qquad
g_{3,P+e_3}+g_{4,P+e_4}=0,\qquad
2g_{1,P+e_1}+g_{4,P+e_4}=0 .
\]

\begin{proposition}\label{necessaryCond}
Assume $\operatorname{rank}R_\lambda=n-1$, and let $Q_1,\dots,Q_{n-1}\in M^+_\lambda$
be linearly independent. If system \eqref{general2} possesses $n-1$
functionally independent local formal  first integrals, then for every
$N\ge2$
\[
\langle Q_i,g_P(a)\rangle=\sum_{j=1}^n q_{i,j}\,g_{j,P+e_j}(a)=0,
\qquad i \in \{1, \dots,n-1\},
\]
for every $P\in\mathcal P$ with $|P| \leq N-1$, where $Q_i=(q_{i,1},\dots,q_{i,n})$
and $g_{j,\alpha}(a)$ are the coefficients of the distinguished normal form of
\eqref{general2}. These are polynomial equations in $a$.
\end{proposition}

\begin{proof}
Assume that system \eqref{general2} possesses $n-1$ functionally independent
local formal first integrals. Then its distinguished normal form
possesses $n-1$ independent formal first integrals, and since
$\operatorname{rank}R_\lambda=n-1$, it follows from
\cite[Proposition~66(c)]{RW} that the monomials $y^{Q_i}$,
$i=1,\dots,n-1$, are first integrals of this normal form. By \eqref{LieQ},
$\langle Q_i,g_P(a)\rangle=0$ for all $P\in\mathcal P$ and, in particular,
for all $P\in\mathcal P$ with $|P|\leq N-1$ for every $N\geq2$.
Since the $g_{j,\alpha}(a)$ are polynomials in $a$, so are
these conditions.
\end{proof}

\begin{remark}\label{remCondA}
The vectors $Q_1,\dots,Q_{n-1}$ span over $\mathbb C$ the hyperplane
\begin{equation*}
    \{v\in\mathbb C^n:\langle v,\lambda\rangle=0\}.
\end{equation*}
Its annihilator with respect
to $\langle\cdot,\cdot\rangle$ is $\mathbb C\lambda$. Hence the conditions of
Proposition~\ref{necessaryCond}, imposed for all $P\in\mathcal P$, mean that
$g_P(a)=c_P(a)\,\lambda$ for some scalars $c_P(a)$.
If all $\lambda_j\neq0$ and $P$ has a component equal to $-1$, then
$g_{j,P+e_j}=0$ for at least one $j$, which forces $c_P=0$. Thus every
resonant term of the normal form that does not contain $y_j$ in the
$j$th equation (such as $y_1^2e_3$ for $\lambda=(1,-1,2,-2)$) must vanish,
and the normal form takes the form
\[
\dot y=\bigl(1+g(y)\bigr)Ay,\qquad g(y)=\sum_{P\in\mathcal P\cap\mathbb N_0^n}c_P\,y^P,
\]
that is, it satisfies Bruno's Simplified Condition~A.
\end{remark}

Our goal is to determine all parameter values $a$ for which system
\eqref{general2} possesses $n-1$ functionally independent analytic first
integrals in a neighborhood of the origin. The following procedure yields
necessary conditions.

\begin{enumerate}
\item[(1)]
Compute the Hilbert basis of the monoid $M_\lambda^+$.

\item[(2)]
Compute $r=\operatorname{rank}R_\lambda$ and choose $r$ linearly independent
vectors $Q_1,\dots,Q_r\in M_\lambda^+$, for instance among the elements of the
Hilbert basis. Since their exponent vectors are linearly independent, the
monomials $y^{Q_1},\dots,y^{Q_r}$ are functionally independent first integrals
of $\dot y=Ay$ (see \cite{Walcher}). If $r<n-1$, then by
Proposition~\ref{prop1} no system of the family has $n-1$ independent
analytic first integrals, and the procedure stops. If $r=n-1$, we proceed.
The choice of $Q_1,\dots,Q_{n-1}$ is irrelevant: every $Q\in M_\lambda^+$ is a
rational linear combination of them, and the conditions in
Proposition~\ref{necessaryCond} are linear in $Q$.

\item[(3)]
Compute the distinguished Poincar\'e--Dulac normal form
\eqref{PoincareDulacNF} of \eqref{general2} through degree $N$. Its
coefficients $g_{j,\alpha}(a)$ are polynomials in $a$ with rational
coefficients, so this step can be carried out symbolically.

\item[(4)]
For $i \in \{1, \dots,n-1\}$ and all $P\in\mathcal P$ with $|P|\le N-1$, compute the
polynomials
\[
\langle Q_i,g_P(a)\rangle=\sum_{j=1}^n q_{i,j}\,g_{j,P+e_j}(a),
\]
that is, the coefficients of $\mathcal{X}_G(y^{Q_i})$ in \eqref{LieQ}. Let
\[
\mathcal{I}_N\subset\mathbb Q[a_1,\ldots,a_s]
\]
be the ideal they generate. By Proposition~\ref{necessaryCond}, every
parameter value for which \eqref{general2} has $n-1$ independent analytic
first integrals lies in $V(\mathcal{I}_N)$.

\item[(5)]
Compute the minimal associated primes of $\mathcal{I}_N$, for example with the
routine \texttt{minAssGTZ}  \cite{DLPS} of  \textsc{Singular} \cite{DGPS},
which is based on \cite{GTZ}. They define the irreducible components of
$V(\mathcal{I}_N)=V(\sqrt{\mathcal{I}_N})$, which are the candidate families.
\end{enumerate}

Since $\mathcal{I}_2\subseteq \mathcal{I}_3\subseteq\cdots$, the varieties $V(\mathcal{I}_k)$ form a
decreasing sequence, which stabilizes by Hilbert's basis theorem. However,
there is no a priori bound on the degree at which this happens. In practice,
one can  increase $N$ until the decomposition of $V(\mathcal{I}_N)$ does not change for
several consecutive values of $N$ or take $N$ equal to the number of parameters of the system. 

This stopping criterion is heuristic.
Rigour is restored by the second part of the method: if every component of
$V(\mathcal{I}_N)$ is shown to consist of maximally integrable systems, then the set of
maximally integrable systems of the family is exactly $V(\mathcal{I}_N)$, because it is
always contained in $V(\mathcal{I}_N)$.
Thus, for each component we then prove sufficiency. By Theorem~\ref{thmLPW},
the existence of $n-1$ independent formal first integrals is equivalent to
the normal form satisfying Bruno's Simplified Condition~A,
$\dot y=(1+g(y))Ay$, in which case $y^{Q_1},\dots,y^{Q_{n-1}}$ are formal
first integrals and, by \cite[Proposition~54]{RW}, there are $n-1$
independent analytic first integrals. Since this property cannot be verified
to all orders by a finite computation, in practice we prove sufficiency by
finding $n-1$ explicit analytic first integrals (polynomial, Darboux, or
given by convergent series) and verifying their functional independence.

Thus, the procedure (which is similar to the one used in \cite{HMRT} for non-Hamiltonian systems) 
reduces the detection of maximally integrable systems in a
parameter family to symbolic computations with normal forms and to the
decomposition of a polynomial ideal. The output is a finite list of
irreducible algebraic subsets of the parameter space that contains all
maximally integrable systems of the family.

\begin{remark}
    One can use the same  procedure to look for $r<n-1$ analytic first integrals. However, in this case there is no guarantee that all $r$ analytic first integrals of the system are determined, since resonant terms of the normalizing transformation may become essential. 
\end{remark}

In the next section we apply the method to the family of quartic Hamiltonians
 with two degrees of freedom and determine the parameter
families for which the corresponding systems are maximally superintegrable.

\section{Finding superintegrable Hamiltonian systems}

Our main interest is in real Hamiltonian systems with two degrees of
freedom whose linear part consists of two harmonic oscillators in $1:2$
resonance. It is, however, convenient to carry out the analysis for
complex systems and to obtain the real systems by restriction. In complex
coordinates the linear part is diagonal, so the resonances and the
Poincar\'e--Dulac normal form are described by monomials. Also,   the results of \cite{LPW,RW} on which our method is
based are formulated for complex analytic systems  and the algebraic
conditions on the parameters are naturally  decomposed over $\mathbb C$.
We therefore work with complex Hamiltonian systems on $\mathbb C^4$ and
identify the real systems as their restrictions to an invariant real
subspace.

The phase-space coordinates are $x=(x_1,x_2,x_3,x_4)\in\mathbb C^4$.
We consider the involution
$$
\rho:\mathbb C^4\to\mathbb C^4,\qquad
\rho(x_1,x_2,x_3,x_4)
=
(\overline{x_2},\overline{x_1},\overline{x_4},\overline{x_3}),
$$
whose fixed-point set
$$
\operatorname{Fix}(\rho)
=
\left\{x\in\mathbb C^4:\ x_2=\overline{x_1},\quad x_4=\overline{x_3}\right\}
$$
is a real four-dimensional subspace, which we identify with $\mathbb R^4$
via \eqref{chgofcoords}.

For a multi-index
$$
\alpha=(\alpha_1,\alpha_2,\alpha_3,\alpha_4)
\in\mathbb Z_{\geq 0}^4,
$$
we define
$$
\alpha^*
=
(\alpha_2,\alpha_1,\alpha_4,\alpha_3).
$$
Then
$$
\overline{{x}^{\alpha}}
=
{x}^{\alpha^*}
\quad
\text{on} \quad \operatorname{Fix}(\rho).
$$

To obtain a real Hamiltonian system on
$\operatorname{Fix}(\rho)$, we consider
\begin{equation}\label{realHamVF}
\dot{x}=i\mathcal{X}_H(x),
\end{equation}
where $\mathcal{X}_H$ is defined by \eqref{theH}. 
Under the reality conditions stated below, its restriction
to $\operatorname{Fix}(\rho)$ has a linearization consisting
of two harmonic oscillators in $1:2$ resonance.
\begin{proposition}\label{prop:real-subfamily}
Assume that
\begin{equation}\label{reality-condition-H}
H\bigl(\rho({x})\bigr)
=
\overline{H({x})}.
\end{equation}
Then the fixed-point set \(\operatorname{Fix}(\rho)\) is invariant under
the flow of system \eqref{realHamVF}. For the Hamiltonian \eqref{Hamiltonian}, condition
\eqref{reality-condition-H} holds whenever
\begin{equation}\label{reality-condition-coeff}
\begin{aligned}
a_{\alpha^*}&=\overline{a_\alpha},
\qquad |\alpha|=3,\\
b_{\alpha^*}&=\overline{b_\alpha},
\qquad |\alpha|=4.
\end{aligned}
\end{equation}
\end{proposition}
\begin{proof}
Let
$$
M:=\operatorname{Fix}(\rho)
=
\left\{ x_2=\overline{x_1},\ x_4=\overline{x_3} \right\}.
$$
If \({x}\in M\), then \(\rho({x})={x}\).
Hence \eqref{reality-condition-H} gives
$$
H({x})=\overline{H({x})}
$$
on $M$, 
so the restriction of \(H\) to \(M\) is real-valued.

Differentiating the identity
$$
H\circ\rho=\overline H
$$
and restricting it to \(M\), we obtain
$$
\frac{\partial H}{\partial x_1}
=
\overline{\frac{\partial H}{\partial x_2}},
\qquad
\frac{\partial H}{\partial x_3}
=
\overline{\frac{\partial H}{\partial x_4}}.
$$
Therefore, for system \eqref{realHamVF},
$$
\dot x_2
=
-i\frac{\partial H}{\partial x_1}
=
\overline{
i\frac{\partial H}{\partial x_2}
}
=
\overline{\dot x_1},
$$
and similarly
$$
\dot x_4=\overline{\dot x_3}.
$$
Thus the vector field is tangent to \(M\), and \(M\) is invariant.

It remains to verify the coefficient condition. For every multi-index
\(\alpha\),
$$
{x}^{\alpha}\circ\rho
=
\overline{{x}^{\alpha^*}}.
$$
Hence
$$
H(\rho({x}))
=
\overline{x_1x_2+2x_3x_4}
+
\sum_{|\alpha|=3}
a_{\alpha^*}\,\overline{{x}^{\alpha}}
+
\sum_{|\alpha|=4}
b_{\alpha^*}\,\overline{{x}^{\alpha}},
$$
whereas
$$
\overline{H({x})}
=
\overline{x_1x_2+2x_3x_4}
+
\sum_{|\alpha|=3}
\overline{a_\alpha}\,\overline{{x}^{\alpha}}
+
\sum_{|\alpha|=4}
\overline{b_\alpha}\,\overline{{x}^{\alpha}}.
$$
Thus \eqref{reality-condition-coeff} implies
$$
H\circ\rho=\overline H.
$$
If \(\alpha=\alpha^*\), condition
\eqref{reality-condition-coeff} simply means that the corresponding
coefficient \(a_\alpha\) or \(b_\alpha\) is real.
\end{proof}

The next statement  shows that, after imposing the reality conditions,
the restriction of the complex Hamiltonian to the invariant real
subspace becomes a real-valued Hamiltonian in canonical coordinates.

\begin{proposition}\label{prop:canonical}
Assume \eqref{reality-condition-coeff} and let $\Phi:\mathbb R^4\to M$ be the
real-linear isomorphism \eqref{chgofcoords}, $M=\operatorname{Fix}(\rho)$.
Then $K=H\circ\Phi$ is real-valued and
$\Phi^*\omega_M=dq_1\wedge dp_1+dq_2\wedge dp_2$, where
$\omega_M=-i\,(dx_1\wedge dx_2+dx_3\wedge dx_4)|_M$. Moreover, $\Phi$ conjugates
the restriction of \eqref{realHamVF} to $M$ with the real Hamiltonian system
\begin{equation}\label{realK}
\dot q_j=\frac{\partial K} {\partial p_j},\qquad
\dot p_j=-\frac{\partial K}{\partial q_j},\qquad j=1,2.
\end{equation}
\end{proposition}

\begin{proof}
By Proposition~\ref{prop:real-subfamily}, $H$ is real on $M$ and $M$ is invariant under $i\mathcal{X}_H$. Since $\Phi$ maps $\mathbb R^4$ onto $M$, the function $K=H\circ\Phi$ is real-valued.
Using the change of coordinates \eqref{chgofcoords}, a direct computation gives
\begin{equation*}
    \Phi^*(dx_1\wedge dx_2)=-i\,dp_1\wedge dq_1 \quad \text{and} \quad \Phi^*(dx_3\wedge dx_4)=-i\,dp_2\wedge dq_2,
\end{equation*}
and hence
\begin{equation*}
    \Phi^*\omega_M=dq_1\wedge dp_1+dq_2\wedge dp_2.
\end{equation*}
Let $\omega_{\mathbb C}=dx_1\wedge dx_2+dx_3\wedge dx_4$.
With the convention $\iota_{\mathcal{X}_H}\omega_{\mathbb C}=dH$, we have
\begin{equation*}
    \iota_{i\mathcal{X}_H}(-i\omega_{\mathbb C})
    =(-i)i\,\iota_{\mathcal{X}_H}\omega_{\mathbb C}=dH.
\end{equation*}
Thus $i\mathcal{X}_H$ is the Hamiltonian vector field of $H$ with respect to the symplectic form $-i\omega_{\mathbb C}$. Since $i\mathcal{X}_H$ is tangent to $M$, its restriction to $M$ is the Hamiltonian vector field of $H|_M$ with respect to $\omega_M$.

Denote by $\mathcal{Y}$ the vector field in the real coordinates, defined by $D\Phi\,\mathcal{Y}=(i\mathcal{X}_H)\circ\Phi$. Pulling back the Hamiltonian identity on $M$ by $\Phi$ and using the chain rule, we obtain
\begin{equation*}
    \iota_\mathcal{Y}(\Phi^*\omega_M)=d(H\circ\Phi)=dK.
\end{equation*}
Since $\Phi^*\omega_M=dq_1\wedge dp_1+dq_2\wedge dp_2$, this identity becomes
\begin{equation*}
    \sum_{j=1}^2\left(\dot q_j\,dp_j-\dot p_j\,dq_j\right)
    =
    \sum_{j=1}^2\left(
    \frac{\partial K}{\partial q_j}\,dq_j+
    \frac{\partial K}{\partial p_j}\,dp_j
    \right).
\end{equation*}
Comparing the coefficients of $dq_j$ and $dp_j$, we obtain precisely the real Hamiltonian system \eqref{realK}.
\end{proof}

\begin{cor}\label{cor:realintegrals}
Assume \eqref{reality-condition-coeff}.
System \eqref{theH} admits $k$ functionally independent
analytic first integrals in a neighborhood of the origin
if and only if the real Hamiltonian system \eqref{realK}
admits $k$ functionally independent real-valued
real-analytic first integrals in a neighborhood of the origin.
In particular, system \eqref{theH} is locally analytically
superintegrable if and only if system \eqref{realK}
is locally real-analytically superintegrable.
\end{cor}

Related results concerning Liouville integrability
and the passage between complex Hamiltonian systems
and their real forms can be found in
\cite{GKMV,AF24} (see, in particular,
\cite[Lemma~5.2, Proposition~5.3 and
Theorem~5.4]{AF24}).
In the present setting, the preservation of functional
independence and the first-integral property does not
require pairwise involutivity of the integrals.
For the reader's convenience, we include the proof
for an arbitrary number $k$ of functionally independent
first integrals.

\begin{proof}[Proof of Corollary~\ref{cor:realintegrals}]
Systems \eqref{theH} and \eqref{realHamVF} differ by
the constant factor $i$ and therefore have the same
analytic first integrals. By \eqref{reality-condition-coeff}
the vector field $i\mathcal{X}_H$ is tangent to $M=\operatorname{Fix}(\rho)$,
and by Proposition~\ref{prop:canonical} its restriction to $M$
is $\Phi$-related to the vector field of \eqref{realK}.

\emph{Forward implication.}
Let $F_1,\dots,F_k$ be functionally independent
analytic first integrals of \eqref{theH} on a connected
neighborhood $U\subset\mathbb C^4$ of the origin.
Then the functions
\[
f_j=F_j\circ\Phi,\qquad j=1,\dots,k,
\]
are complex-valued real-analytic first integrals
of \eqref{realK}. Indeed, denoting by $\mathcal{X}_K$ the Hamiltonian
vector field of \eqref{realK}, Proposition~\ref{prop:canonical}
and the chain rule give
\[
\mathcal{X}_K(f_j)
=((i\mathcal{X}_H)(F_j))\circ\Phi
=i(\mathcal{X}_H(F_j))\circ\Phi=0.
\]
Write
\[
f_j=u_j+iv_j,
\]
where $u_j=\operatorname{Re}f_j$ and
$v_j=\operatorname{Im}f_j$ are real-valued
real-analytic functions of the real variables $(q,p)$.
Since the vector field of \eqref{realK} is real,
both $u_j$ and $v_j$ are first integrals
of \eqref{realK}.
It remains to show that among these $2k$ real-valued
first integrals there exist $k$ functionally independent
ones.

Let
\[
Z=\{x\in U:\ (dF_1\wedge\cdots\wedge dF_k)(x)=0\}.
\]
By the functional independence of $F_1,\dots,F_k$,
$Z$ is a proper analytic subset of $U$, defined by the
vanishing of the $k\times k$ minors of the Jacobian matrix
of $(F_1,\dots,F_k)$.
Since $M$ is a maximal totally real subspace of $\mathbb C^4$
and $U$ is connected, an analytic function on $U$ that
vanishes on a relatively open subset of $M\cap U$ vanishes
identically on $U$. Applying this to the minors, we see that
$(M\cap U)\setminus Z$ is open and dense in $M\cap U$.

Let $V\subset\Phi^{-1}(M\cap U)$ be a connected neighborhood
of the origin in $\mathbb R^4$, and choose
$x^0\in\Phi(V)\setminus Z$, which is possible by density.
Put $\xi^0=\Phi^{-1}(x^0)\in V$.

The restrictions of $dF_1(x^0),\dots,dF_k(x^0)$ to
$T_{x^0}M$ are linearly independent over $\mathbb C$.
Indeed, if $\sum_j c_j\,dF_j(x^0)$ vanishes on $T_{x^0}M$
for some $c_j\in\mathbb C$, then by $\mathbb C$-linearity it
vanishes on $T_{x^0}M+iT_{x^0}M=T_{x^0}\mathbb C^4$, so
$c_1=\dots=c_k=0$. Since $D\Phi(\xi^0)$ is a real-linear
isomorphism of $\mathbb R^4$ onto $T_{x^0}M$, we obtain
\[
\operatorname{rank}_{\mathbb C}
\frac{\partial(f_1,\dots,f_k)}
     {\partial(q_1,q_2,p_1,p_2)}(\xi^0)=k.
\]
Since $df_j=du_j+i\,dv_j$, this implies
\[
\operatorname{rank}_{\mathbb R}
\frac{\partial(u_1,\dots,u_k,v_1,\dots,v_k)}
     {\partial(q_1,q_2,p_1,p_2)}(\xi^0)
\geq k.
\]
Indeed, if the real covectors $du_j(\xi^0),dv_j(\xi^0)$ spanned
a real subspace of dimension less than $k$, the covectors
$df_j(\xi^0)$ would lie in its complexification, whose complex
dimension is less than $k$.

Hence we can select $k$ functions among
$u_1,\dots,u_k,v_1,\dots,v_k$ whose differentials are linearly
independent at $\xi^0$. For the selected functions, some
$k\times k$ minor of their Jacobian matrix is a real-analytic
function on $V$ that does not vanish at $\xi^0$. Since $V$ is
connected, its zero set is a closed nowhere dense subset of $V$
of measure zero. Thus the selected functions are functionally
independent real-valued real-analytic first integrals of
\eqref{realK} on $V$. This proves the forward implication.

\emph{Converse implication.}
Let $g_1,\dots,g_k$ be functionally independent
real-valued real-analytic first integrals of \eqref{realK}
in a neighborhood of the origin. Each $g_j$ admits a
complex analytic extension $\widetilde g_j$, and we may take
these extensions to be defined on a common connected
neighborhood of the origin in $\mathbb C^4$.
Let $\Phi_{\mathbb C}$ denote the complexification
of the real-linear isomorphism $\Phi$; it is an invertible
complex-linear map with $\Phi_{\mathbb C}|_{\mathbb R^4}=\Phi$.
Put
\[
F_j=\widetilde g_j\circ\Phi_{\mathbb C}^{-1},
\qquad j=1,\dots,k.
\]
These functions are analytic on a connected neighborhood $W$
of the origin in $\mathbb C^4$, and $F_j|_{M\cap W}=g_j\circ\Phi^{-1}$.
Since $i\mathcal{X}_H$ is tangent to $M$ and $\Phi$-related to the vector
field of \eqref{realK} on $M$, and since $g_j\circ\Phi^{-1}$ is
a first integral of this restriction, we obtain
\[
0=((i\mathcal{X}_H)(F_j))|_{M\cap W}
=i\,\mathcal{X}_H(F_j)|_{M\cap W},
\]
and hence
\[
\mathcal{X}_H(F_j)|_{M\cap W}=0.
\]
The function $\mathcal{X}_H(F_j)$ is analytic on $W$, $W$ is connected,
and $M$ is a maximal totally real subspace. By the uniqueness
theorem for analytic functions,
\[
\mathcal{X}_H(F_j)\equiv0 \quad\text{on } W.
\]
Thus $F_1,\dots,F_k$ are analytic first integrals of \eqref{theH}.

Finally, the restriction of
$d\widetilde g_1\wedge\cdots\wedge d\widetilde g_k$ to
$\mathbb R^4$ coincides with the complexification of
$dg_1\wedge\cdots\wedge dg_k$, which does not vanish
identically. Hence $\widetilde g_1,\dots,\widetilde g_k$
are functionally independent, and, since $\Phi_{\mathbb C}$
is an invertible complex-linear map, so are
$F_1,\dots,F_k$. This completes the proof.
\end{proof}

We now apply the approach developed in the previous section
to the system generated by the quartic Hamiltonian
\eqref{Hamiltonian}.
We first impose the coefficient conditions \eqref{reality-condition-coeff}, which ensure that $\operatorname{Fix}(\rho)$ is an invariant real four-dimensional subspace of system \eqref{realHamVF}. The restriction to this subspace becomes a real Hamiltonian system through the change of coordinates \eqref{chgofcoords}. For the symbolic computations, we further assume that all coefficients $a_\alpha$ and $b_\alpha$ are real. Then conditions \eqref{reality-condition-coeff} reduce to $a_{\alpha^*}=a_\alpha$ and $b_{\alpha^*}=b_\alpha$. We further  set the following coefficients to zero:
\begin{equation}\label{parameters}
    \begin{aligned}
        &a_{0030}=a_{1002}=a_{1020}=a_{1110}=a_{0021}
        =b_{0040}=b_{1003}=b_{2002}=b_{3001}=b_{1030}=\\
        &b_{1102}=b_{2101}=b_{3100}=b_{1201}=b_{3010}
        =b_{0013}=b_{1012}=b_{2011}=b_{1021}=0.
    \end{aligned}
\end{equation}

The restrictions above are imposed for reasons of computational feasibility.
The general Hamiltonian \eqref{Hamiltonian} has $20$ cubic and $35$ quartic
coefficients. Under the reality condition \eqref{reality-condition-coeff} with
real coefficients, the conjugate pairs $\alpha\neq\alpha^*$ give $10$ cubic and
$16$ quartic parameters, and the three self-conjugate quartic monomials
$x^2y^2$, $xyzw$, $z^2w^2$ give three more, so the family still depends on
$29$ real parameters. For a family of this size, the coefficients of the normal form through degree $N=9$ are high-degree polynomials in the
parameters with a very large number of terms, and the decomposition of the
resulting ideal into its minimal associated primes is out of reach.
We therefore consider the $10$-parameter subfamily obtained by setting the
coefficients in \eqref{parameters} equal to zero.  The method of Section~2
applies in principle to the full family \eqref{Hamiltonian}. Only the size of
the computations limits it. Consequently, the classification obtained below is
complete for this subfamily, but not for the general family
\eqref{Hamiltonian}.

By the pairwise equalities above, the coefficient with the conjugate index $\alpha^*$ also vanishes for each coefficient listed in \eqref{parameters}. For simplicity, we henceforth write
$(x,y,z,w)=(x_1,x_2,x_3,x_4)$.
The Hamiltonian in this case is 
\begin{equation}\label{generalHamiltonian}
\begin{aligned}
H ={}& xy+2zw
+a_{3000}(x^3+y^3)
+a_{2100}(x^2y+xy^2)\\
&+a_{2010}(x^2z+y^2w)
+a_{0111}(x+y)zw
+a_{2001}(x^2w+y^2z)\\
&+b_{4000}(x^4+y^4)
+b_{2200}x^2y^2
+b_{0202}(x^2z^2+y^2w^2)+b_{1111}xyzw
+b_{0022}z^2w^2.
\end{aligned}
\end{equation}
and the corresponding system \eqref{theH} is
\begin{equation}\label{HamiltonianSystem}
\begin{aligned}
\dot{x} ={}&
x+a_{2100}x^2+2a_{2010}wy+2a_{2001}yz
+2b_{0202}w^2y+2a_{2100}xy+ \\ & 2b_{2200}x^2y
+3a_{3000}y^2+4b_{4000}y^3+a_{0111}wz+b_{1111}wxz, \\[1mm]
\dot{y} ={}&
-y-3a_{3000}x^2-4b_{4000}x^3
-2a_{2100}xy-a_{2100}y^2-2b_{2200}xy^2 \\ & -a_{0111}wz
-2a_{2010}xz-2a_{2001}xw -b_{1111}wyz-2b_{0202}xz^2, \\[1mm]
\dot{z} ={}&
2z+a_{2010}y^2+a_{2001}x^2
+2b_{0202}wy^2+a_{0111}xz\\
&+a_{0111}yz+b_{1111}xyz
+2b_{0022}wz^2, \\[1mm]
\dot{w} ={}&
-2w-a_{0111}wx-a_{2010}x^2
-a_{2001}y^2-a_{0111}wy\\
&-b_{1111}wxy-2b_{0022}w^2z
-2b_{0202}x^2z.
\end{aligned}
\end{equation}
Its linearization is 
\be \label{linp}
\dot x=x,\qquad
\dot y=-y,\qquad
\dot z=2z,\qquad
\dot w=-2w.
\ee
The first step of the procedure is to compute a Hilbert basis of $M_\lambda^+$. When all eigenvalues of the linear part are rational, this can be done using the algorithm described in \cite{St-AIT}; for algebraic eigenvalues, one may use the algorithm of \cite{GJR}. In our case the Hilbert basis can be readily determined and is given by
$$ \{ (1,1,0,0),\ (0,0,1,1),\ (2,0,0,1),\ (0,2,1,0) \},
$$
whose elements correspond to the monomials
$x y,\ z w,\ x^2w,\ y^2z$.
These vectors satisfy the single relation
$(2,0,0,1)+(0,2,1,0)=2(1,1,0,0)+(0,0,1,1)$, so $\operatorname{rank}R_\lambda=3$
and any three of them are linearly independent. In the second step, we choose three functionally independent
monomial first integrals $\phi_1=y_1y_2$, $\phi_2=y_3y_4$, and
$\phi_3=y_1^2y_4$ of the linear system $\dot{y}=Ay$.

In the third step, using the algorithm of \cite{Wal}, we compute the
distinguished normal form of \eqref{HamiltonianSystem} through degree $N=9$,
\begin{equation}\label{nf1}
\dot y_j=\lambda_jy_j+G_j(y),\qquad j \in \{1,2,3,4\},\qquad \lambda=(1,-1,2,-2),
\end{equation}
where $G_j$ contains only resonant monomials. Note that $G_j$ need not be
divisible by $y_j$. For instance, $y_2y_3e_1$ and $y_1^2e_3$ are resonant.

In the fourth step, we require that $\phi_1,\phi_2,\phi_3$ be first integrals
of \eqref{nf1}, i.e.
\begin{equation}\label{exprConds}
y_2G_1+y_1G_2\equiv0,\qquad
y_4G_3+y_3G_4\equiv0,\qquad
2y_1y_4G_1+y_1^2G_4\equiv0 .
\end{equation}
The left-hand sides are polynomials in $y_1, y_2, y_3$ and $y_4$ whose coefficients are
polynomials in the parameters, and equating these coefficients to zero gives,
by Proposition~\ref{necessaryCond}, necessary conditions for
\eqref{HamiltonianSystem} to admit three independent analytic first integrals.

The quadratic part of \eqref{nf1} consists of the resonant quadratic terms of
\eqref{HamiltonianSystem}, which all come from the terms
$a_{2001}(x^2w+y^2z )$ of the Hamiltonian:
\[
G^{(2)}=a_{2001}\bigl(2y_2y_3,\,-2y_1y_4,\,y_1^2,\,-y_2^2\bigr)^{\top}.
\]
Hence the lowest-order parts of \eqref{exprConds} are
\[
2a_{2001}\,(y_2^2y_3-y_1^2y_4),\qquad
a_{2001}\,(y_1^2y_4-y_2^2y_3),\qquad
a_{2001}\,(4y_1y_2y_3y_4-y_1^2y_2^2),
\]
so the existence of three independent first integrals requires $a_{2001}=0$.
For the general complex family \eqref{Hamiltonian} the same argument gives
$a_{2001}=a_{0210}=0$.

Let $\mathcal{I}_9$ denote the ideal generated by the polynomial conditions obtained
from the normal form through degree $N=9$, and let $V(\mathcal{I}_9)$ be its
variety. Since the number and degrees of these polynomials increase
rapidly, we do not display them here. To determine the irreducible
components of $V(\mathcal{I}_9)$, we computed the minimal associated primes of
$\mathcal{I}_9$ in \texttt{Singular} \cite{DGPS}, using the routine
\texttt{minAssGTZ} \cite{DLPS}, which is based on the
Gianni--Trager--Zacharias algorithm \cite{GTZ}.  It yields exactly three components, which
are listed in Theorem~\ref{superintegrability}. In the next section we
prove that every system in each of them is superintegrable.

\section{Proof of superintegrability}\label{sec:si_proof}

In this section we show that the necessary conditions obtained above 
are also sufficient. For each of the three components
of $V(\mathcal{I}_9)$ we construct three functionally independent analytic first
integrals explicitly. Together with Proposition~\ref{necessaryCond},
this yields the following classification.

\begin{theorem}\label{superintegrability}
System \eqref{HamiltonianSystem} is locally maximally superintegrable, i.e.\ it
has three functionally independent analytic first integrals in a neighborhood
of the origin, if and only if $a_{2001}=0$ and one of the following holds:
\begin{enumerate}
\item $a_{3000}=a_{2100}=a_{2010}=a_{0111}=0$, $b_{4000}=b_{0202}=0$,
      $b_{2200}=\frac{b_{0022}}{4}$, $b_{1111}=b_{0022}$,
\item $a_{3000}=a_{2100}=a_{2010}=0$, $b_{4000}=b_{2200}=b_{0202}=b_{1111}=0$,
      $b_{0022}=a_{0111}^2$,
\item $a_{2010}=0$, $a_{3000}=-\frac{a_{0111}}{4}$, $a_{2100}=\frac{a_{0111}}{4}$,
      $b_{4000}=-\frac{a_{0111}^2}{16}$, $b_{2200}=\frac{a_{0111}^2}{8}$,
      $b_{0202}=b_{1111}=b_{0022}=0$.
\end{enumerate}
\end{theorem}

\begin{proof}
\emph{Necessity.} By Proposition~\ref{necessaryCond}, the parameters of a
locally maximally superintegrable system lie in $V(\mathcal{I}_9)$, whose
irreducible components are exactly the varieties defined by
conditions~1--3.

\emph{Sufficiency} is proved case by case below. Throughout, analytic
functions on a connected neighborhood of the origin are functionally
independent as soon as some maximal minor of their Jacobian matrix is
not identically zero.

\textbf{Case 1.} The corresponding Hamiltonian system in this case is
\begin{equation}\label{case1}
    \begin{aligned}
        \dot{x} &= x\left(1 + \frac{b_{0022}}{2} x y + b_{0022} z w \right),\\
        \dot{y} &= -y \left(1 + \frac{b_{0022}}{2} x y + b_{0022} z w\right),\\
        \dot{z} &= 2z\left(1 + \frac{b_{0022}}{2} x y + b_{0022} z w \right),\\
        \dot{w} &= -2w\left(1 + \frac{b_{0022}}{2} x y + b_{0022} z w \right).
    \end{aligned}
\end{equation}
After the time rescaling
$$\frac{d \tau}{dt} = 1 + \frac{b_{0022}}{2} x y + b_{0022} z w,$$ the system becomes
\begin{equation}\label{case1.2}
        \frac{dx}{d\tau} = x, \quad \frac{dy}{d\tau} = -y, \quad
        \frac{dz}{d\tau} = 2z, \quad \frac{dw}{d\tau} = -2w.
\end{equation}
Since $d\tau/dt\neq0$ near the origin, systems \eqref{case1} and
\eqref{case1.2} have the same first integrals there. The functions
$I_1=xy$, $I_2=zw$ and $I_3=x^2w$ are first integrals of
\eqref{case1.2}, and they are functionally independent, since
\begin{equation*}
    \det \frac{\partial(I_1,I_2,I_3)}{\partial(y,w,z)}=-x^3w\not\equiv0.
\end{equation*}
Hence system \eqref{case1} is locally analytically superintegrable.

For illustration, we write down the corresponding real system. Setting
$y=\bar x$, $w=\bar z$ and applying the change of coordinates
\eqref{chgofcoords}, we obtain the real Hamiltonian
$$
K=J_1+2J_2+\frac{b_{0022}}{4} (J_1+2J_2)^2,
\qquad
J_1=\frac12(p_1^2+q_1^2),\quad J_2=\frac12(p_2^2+q_2^2),
$$
whose quadratic part corresponds to two harmonic oscillators with
frequencies $1$ and $2$.

\textbf{Case 2.} 
The Hamiltonian system arising from the conditions in this case is
\begin{equation}\label{case2}
    \begin{aligned}
        \dot{x} &= x+a_{0111}wz,\\
        \dot{y} &= -y-a_{0111}wz,\\
        \dot{z} &= z\left(2+a_{0111}(x+y)
        +2a_{0111}^{2}wz\right),\\
        \dot{w} &= -w\left(2+a_{0111}(x+y)
        +2a_{0111}^{2}wz\right).
    \end{aligned}
\end{equation}
A direct calculation shows that $I_2=zw$ is a first integral. Define
\[
X=x+a_{0111}I_2,\qquad Y=y+a_{0111}I_2.
\]
Since $I_2$ is constant along trajectories, we have
\[
\dot X=\dot x=x+a_{0111}I_2=X,
\qquad
\dot Y=\dot y=-y-a_{0111}I_2=-Y.
\]
Since $x+y=X+Y-2a_{0111}I_2$, the last two equations of
\eqref{case2} become
\begin{equation}\label{secondeqs}
\dot z=z\bigl(2+a_{0111}(X+Y)\bigr),\qquad
\dot w=-w\bigl(2+a_{0111}(X+Y)\bigr).
\end{equation}
Set
\[
Z=z\,e^{-a_{0111}(X-Y)},\qquad
W=w\,e^{a_{0111}(X-Y)}.
\]
Since $\dot X=X$ and $\dot Y=-Y$, we have
$\frac{d}{dt}\bigl(a_{0111}(X-Y)\bigr)=a_{0111}(X+Y)$,
and therefore
\[
\dot Z=2Z,\qquad \dot W=-2W.
\]
The transformation $(x,y,z,w)\mapsto(X,Y,Z,W)$ is analytic and its
Jacobian matrix at the origin is the identity, so it is a local analytic
change of coordinates. In the new coordinates system \eqref{case2} becomes
\[
\dot X=X,\qquad \dot Y=-Y,\qquad
\dot Z=2Z,\qquad \dot W=-2W,
\]
that is, system \eqref{case2} is analytically linearizable.
It follows that $Y^2Z$ is a first integral. Returning to the
original coordinates, we obtain
\[
I_3=Y^2Z=z(y+a_{0111}wz)^2e^{-a_{0111}(x-y)}.
\]
Thus system \eqref{case2} possesses the three analytic first integrals
\[
H,\qquad I_2=zw,\qquad
I_3=z(y+a_{0111}wz)^2e^{-a_{0111}(x-y)},
\]
which are functionally independent, since
\[
\det\frac{\partial(H,I_2,I_3)}{\partial(x,z,w)}
=-ze^{-a_{0111}(x-y)}(y+a_{0111}zw)^3\not\equiv0 .
\]
Hence system \eqref{case2} is locally analytically superintegrable.

\textbf{Case 3.} 
The Hamiltonian system for this case is
\begin{equation}\label{case3}
    \begin{aligned}
    \dot{x} &= \frac{1}{4}\left( 4x + a_{0111}x^{2} + 2a_{0111}xy
    + a_{0111}^{2}x^{2}y - 3a_{0111}y^{2} - a_{0111}^{2}y^{3}
    + 4a_{0111}wz \right),\\
    \dot{y} &= \frac{1}{4}\left(3a_{0111}x^{2} + a_{0111}^{2}x^{3}
    - 4y - 2a_{0111}xy - a_{0111}y^{2} - a_{0111}^{2}xy^{2}
    - 4a_{0111}wz \right),\\
    \dot{z} &= z \left(2 + a_{0111}x + a_{0111}y\right),\\
    \dot{w} &=  -w\left(2 + a_{0111}x + a_{0111}y\right).
    \end{aligned}
\end{equation}
The function $I_2=zw$ is a first integral of this system. Define
$$
X=x+a_{0111} I_2 + \frac{a_{0111}}{4}(x^2-y^2), \qquad
Y=y+a_{0111}I_2+\frac{a_{0111}}{4}(y^2-x^2).
$$
The transformation $(x,y,z,w)\mapsto(X,Y,z,w)$ has the
identity matrix as its Jacobian matrix at the origin,
and is therefore a local analytic change of coordinates.
A direct computation yields
\begin{equation*}
    \begin{aligned}
        \dot X &= X \left(1+\frac{a_{0111}}{2}(x+y)\right)
        = X \left(1+\frac{a_{0111}}{2}(X+Y-2a_{0111}I_2)\right), \\
        \dot Y &= - Y \left(1+\frac{a_{0111}}{2} (x+y)\right)
        = -Y \left(1+\frac{a_{0111}}{2}(X+Y-2a_{0111}I_2)\right),
    \end{aligned}
\end{equation*}
and
\begin{equation*}
    \begin{aligned}
        \dot{z} &= 2 z \left(1+\frac{a_{0111}}{2}(X+Y-2a_{0111}I_2)\right), \\
        \dot{w} &= -2 w \left(1+\frac{a_{0111}}{2}(X+Y-2a_{0111}I_2) \right).
    \end{aligned}
\end{equation*}
Therefore, after the time rescaling
$\frac{d\tau}{dt} = 1+\frac{a_{0111}}{2}(X+Y-2a_{0111}I_2)$, which does
not vanish near the origin, we obtain the system
$$\frac{dX}{d\tau} = X, \quad \frac{dY}{d\tau} = -Y, \quad
\frac{dz}{d\tau} = 2z, \quad \frac{dw}{d\tau} = -2w.$$
For this system $I_3=Y^2z$ is a first integral, and hence it is also a
first integral of \eqref{case3}. In the original coordinates,
$$ I_3 = z\left(y+a_{0111} wz+\frac{a_{0111}}{4} (y^2-x^2) \right)^2.$$
Hence system \eqref{case3} possesses the three analytic first integrals
$$
H,\qquad I_2 = zw, \qquad
I_3 = z\left(y+a_{0111}wz+\frac{a_{0111}}{4}(y^2-x^2) \right)^2 .
$$
To verify their functional independence, observe that
\[
H=XY+2I_2-a_{0111}^{\,2}I_2^2 .
\]
In the coordinates $(X,Y,z,w)$ we have $I_2=zw$ and $I_3=Y^2z$, and
\[
\det\frac{\partial(H,I_2,I_3)}{\partial(X,Y,w)}=-2Y^2z^2\not\equiv0 .
\]
Since $(x,y,z,w)\mapsto(X,Y,z,w)$ is a local analytic change of
coordinates, $H$, $I_2$ and $I_3$ are functionally independent also in
the original coordinates. Hence system \eqref{case3} is locally
analytically superintegrable.

Finally, by Corollary~\ref{cor:realintegrals}, in all three cases the
corresponding real systems \eqref{realK} are locally real-analytically
maximally superintegrable.
\end{proof}

\begin{remark}
Since $\operatorname{rank}R_\lambda=3$, by Theorem~\ref{thmLPW} a system of the family is locally maximally superintegrable if and only if it is analytically orbitally linearizable, that is, it admits an analytic transformation to a normal form given by
\begin{equation*}
    \dot{y}=(1+g(y))A y,
\end{equation*}
where $g$ is an analytic first integral of the linear system and $g(0)=0$. The three cases differ in whether $g$ can be taken to be identically zero. The system of Case~2 is analytically linearizable, whereas the system of Case~1 with $b_{0022}\neq0$ is only analytically orbitally linearizable, since it is already in normal form with
\begin{equation*}
    g=\frac{b_{0022}}{2}xy+b_{0022}zw\not\equiv0.
\end{equation*}
Similarly, in Case~3 the quadratic homogeneous part of $g$ is
\begin{equation*}
    g^{(2)}=-\frac{a_{0111}^{2}}{2}(xy+2zw),
\end{equation*}
so the system is only analytically orbitally linearizable whenever $a_{0111}\neq0$.
\end{remark}

\begin{remark}
The linearizability of Case~2 can also be obtained by a finite
algebraic computation. Writing the system in the form
$\dot x_k=x_k(\lambda_k+\sum_Q F_{Q,k}x^Q)$, the Lie algebra generated by
its nonlinear components that are homogeneous with respect to the degree $Q$ is the five-dimensional Heisenberg
algebra, and normalization inside this algebra terminates after one Lie
transformation and yields the linear part. 
Details are 
given in \cite{JPR2026}.
\end{remark}


\section{Perturbations and bifurcations}\label{sec:perturbations}

In this section we study numerically how the dynamics of the real systems
changes when the parameter relations of Theorem~\ref{superintegrability}
are violated. The perturbed systems remain Hamiltonian, so every trajectory
lies on an energy level $K=h$, but the additional first integrals are in
general destroyed. We show that, depending on which relations are
violated, the systems pass from superintegrability through (approximate)
Liouville integrability to mixed regular--chaotic dynamics, and that
increasing the energy produces a bifurcation of the central periodic
orbit.

The additional first integrals of the real systems are obtained
by composing the complex first integrals constructed above with
the change of coordinates \eqref{chgofcoords} and taking their
real parts. For simplicity, we retain the notation $I_3$ for
$\operatorname{Re}(I_3\circ\Phi)$ in the real coordinates.

\subsection{The real systems}\label{subsec:realsystems}

Under the reality conditions \eqref{reality-condition-coeff} with real
coefficients and $a_{2001}=0$, the change of coordinates
\eqref{chgofcoords} transforms the Hamiltonian \eqref{generalHamiltonian}
into
\begingroup
\small
\begin{equation}\label{Kgen}
\begin{aligned}
K={}&\frac{p_1^2+q_1^2}{2}+p_2^2+q_2^2
+\frac{a_{3000}}{\sqrt2}\bigl(p_1^3-3p_1q_1^2\bigr)
+\frac{a_{2100}}{\sqrt2}\,p_1\bigl(p_1^2+q_1^2\bigr)\\
&+\frac{a_{2010}}{\sqrt2}\bigl(p_1^2p_2-p_2q_1^2-2p_1q_1q_2\bigr)
+\frac{a_{0111}}{\sqrt2}\,p_1\bigl(p_2^2+q_2^2\bigr)
+\frac{b_{4000}}{2}\bigl(p_1^4-6p_1^2q_1^2+q_1^4\bigr)\\
&+\frac{b_{2200}}{4}\bigl(p_1^2+q_1^2\bigr)^2
+\frac{b_{0202}}{2}\bigl(p_1^2p_2^2+q_1^2q_2^2-p_1^2q_2^2-p_2^2q_1^2-4p_1p_2q_1q_2\bigr)\\
&+\frac{b_{1111}}{4}\bigl(p_1^2+q_1^2\bigr)\bigl(p_2^2+q_2^2\bigr)
+\frac{b_{0022}}{4}\bigl(p_2^2+q_2^2\bigr)^2 ,
\end{aligned}
\end{equation}
\endgroup
with equations of motion \eqref{realK}. All examples below are obtained
from \eqref{Kgen} by fixing the parameters. Since the coefficients are
real, $K(-q,p)=K(q,p)$, so the systems are reversible with respect to
$(q,p,t)\mapsto(-q,p,-t)$.

Table~\ref{tab:cases} lists the parameter values of the three
superintegrable families. Recall that $J_k=\frac12(p_k^2+q_k^2)$ for $k=1, 2$ and put
$R=p_2^2+q_2^2 = 2 J_2$. By Corollary~\ref{cor:realintegrals}, the real systems
are locally maximally superintegrable. Their additional first integrals
are the real parts of the complex integrals found in
Section~\ref{sec:si_proof}.

\begin{table}[H]
\centering
\small
\begin{tabular}{c|ccccccccc}
Case & $a_{3000}$ & $a_{2100}$ & $a_{2010}$ & $a_{0111}$ & $b_{4000}$ & $b_{2200}$ & $b_{0202}$ & $b_{1111}$ & $b_{0022}$\\
\hline
1 & $0$ & $0$ & $0$ & $0$ & $0$ & $\frac{b}{4}$ & $0$ & $b$ & $b$\\[1mm]
2 & $0$ & $0$ & $0$ & $a$ & $0$ & $0$ & $0$ & $0$ & $a^2$\\[1mm]
3 & $-\frac{a}{4}$ & $\frac{a}{4}$ & $0$ & $a$ & $-\frac{a^2}{16}$ & $\frac{a^2}{8}$ & $0$ & $0$ & $0$
\end{tabular}
\caption{Parameter values of the superintegrable families, with
$a_{2001}=0, a=a_{0111}$ and $b=b_{0022}$.}
\label{tab:cases}
\end{table}

\textbf{Case 1.} Here $K=J_1+2J_2+\frac{b}{4}(J_1+2J_2)^2$, and
\[
J_1,\qquad J_2,\qquad
I_3=\frac{1}{2\sqrt2}\bigl(p_1^2p_2-p_2q_1^2+2p_1q_1q_2\bigr)
\]
are functionally independent first integrals, and $K$ is a function of
$J_1$ and $J_2$. All nonstationary orbits sufficiently close to the origin are periodic, with the
common frequency factor $1+\frac{b}{2}(J_1+2J_2)$ depending on the
energy.

\textbf{Case 2.} Here
$K=J_1+R+\frac{a}{\sqrt2}\,p_1R+\frac{a^2}{4}R^2$, and the first integrals
are $K$, $J_2$ and
\[
I_3=\frac{1}{2\sqrt2}\Bigl\{\cos\theta\bigl[p_2(U^2-q_1^2)+2Uq_1q_2\bigr]
+\sin\theta\bigl[q_2(U^2-q_1^2)-2Uq_1p_2\bigr]\Bigr\},
\]
where $U=p_1+\frac{a}{\sqrt2}R$ and $\theta=\sqrt2\,a\,q_1$.

\textbf{Case 3.} Here
$K=J_1+R+\frac{a}{\sqrt2}\,p_1(R+q_1^2)+\frac{a^2}{4}p_1^2q_1^2$, and the
first integrals are $K$, $J_2$ and the polynomial
\[
I_3=\frac{1}{2\sqrt2}\bigl[p_2(U^2-S^2q_1^2)+2USq_1q_2\bigr],\qquad
S=1+\frac{a}{\sqrt2}\,p_1,
\]
where $U$ is the same expression as in Case 2.
\subsection{Numerical setup}

All Poincar\'e sections are taken on the surface $q_2=0$, $\dot q_2>0$, on
a fixed energy level $K=h$, and are plotted in the coordinates
$(p_1,q_1)$. The equations \eqref{realK} were integrated with
\texttt{NDSolve} in \textsc{Mathematica}, with \texttt{PrecisionGoal} and
\texttt{AccuracyGoal} both set to $12$, over the time interval $[0,3000]$,
which corresponds to about $10^3$ crossings of the section, depending on the trajectory and the energy level. The crossings
were detected with \texttt{WhenEvent}, recording a point whenever
$q_2=0$ and $\dot q_2=\partial K/\partial p_2>0$. Along every computed orbit, the absolute energy error $|K-h|$ stayed below $4\cdot10^{-9}$.

The initial conditions were taken on the section, with $p_2$
determined from the equation $K|_{q_2=0}=h$ as the root of
smallest modulus satisfying $\frac{\partial K}{\partial p_2}>0$.
Initial points $(p_1,q_1)$ were placed on
two lines crossing the relevant structures: the symmetry axis $q_1=0$,
which meets every invariant curve around the central fixed point, and a
line $p_1=\mathrm{const}$ through the islands. For the example of
Section~\ref{subsec:bifurcation} we used the points $(p_1,0)$,
$p_1\in[-0.9,0.3]$, and $(-0.25,q_1)$, $q_1\in[0.02,0.6]$, with step
$0.02$ (for $h=0.05$, where the section is smaller, $p_1\in[-0.35,0.3]$
and $(-0.036,q_1)$, $q_1\in[0.01,0.32]$, with step $0.01$). Initial points
outside the allowed region, where no such root exists, were discarded.
By the reversibility noted in Section~\ref{subsec:realsystems}, the
reflection $q_1\mapsto-q_1$ maps the section points of an orbit to those
of another orbit; we therefore start orbits only with $q_1\ge0$ and plot
each orbit together with its mirror image.

For the example of Section~\ref{subsec:bifurcation},
none of the numerically computed trajectories reached
the cut-off $\max(|p_1|,|p_2|,|q_1|,|q_2|)=10$
during the integration interval.

Periodic orbits were computed as fixed points of the Poincar\'e map $P$
(or of $P^2$) with \texttt{FindRoot}. Symmetric periodic orbits were
located as zeros of the $q_1$-component of $P(p_1,0)$: by reversibility,
a point of the axis $q_1=0$ that is mapped back to this axis lies on a
periodic orbit of period one or two. Their stability was determined from
the trace of the Jacobian of $P$ (or $P^2$), computed by central
differences with step $10^{-6}$, and the trace was followed in $h$ by
numerical continuation.

\subsection{From superintegrability to chaos}\label{subsec:transition}

We illustrate the transition with Case~1, $b_{0022}=1$, on the energy
level $h = 0.2$.

\emph{Superintegrable system.} For the parameters of Case~1 the vector field is
the linear vector field multiplied by the factor $1+\frac{b_{0022}}{2}(J_1+2J_2)$,
which is constant along orbits. Hence both oscillators rotate in exact
$1:2$ ratio on every orbit, and each orbit with $J_1, J_2 > 0$ meets the section $q_2=0$,
$\dot q_2>0$ in exactly two points, $(p_1,q_1)$ and $(-p_1,-q_1)$.  The Poincar\'e map is thus the rotation by $\pi$. Consequently, a generic trajectory intersects the section in only two distinct points, so its successive intersections do not trace an invariant curve.

\emph{Intermediate family.} In the Hamiltonian literature, the dynamics
near a resonant equilibrium is usually studied by means of the Birkhoff
normal form, obtained by symplectic transformations (see, e.g.,
\cite{SVM}). Here we proceed differently and use the distinguished
Poincar\'e--Dulac normal form and the monomial integrals of
Section~\ref{sec2}: we perturb a superintegrable system so that the conditions for one monomial integral are violated, while those for the
other two still hold up to a certain order. 

Let
$a_{2010}=a_{3000}=a_{0111}=0$, with $a_{2100}, b_{0202}$ and $b_{4000}$ arbitrary and $b_{1111}=b_{0022}$, $b_{2200}=\frac{b_{0022}}{4}$ as in
Case~1. We computed the normal form of these systems through degree~$8$.
The Lie derivatives $\mathcal{X}_G(y_1y_2)$ and $\mathcal{X}_G(y_3y_4)$ vanish through this
degree, so $y_1y_2$ and $y_3y_4$, which correspond to the actions $J_1$
and $J_2$, are first integrals of the truncated normal form, whereas
$\mathcal{X}_G(y_1^2y_4)$ does not vanish for generic values of the parameters.

Transforming $y_1y_2$ and $y_3y_4$ back to the original coordinates gives
two approximate first integrals. Since the system has two degrees of
freedom, either of them together with $K$ would suffice for Liouville
integrability, if it persisted as an exact analytic first integral.
Whether this is the case is not decided by the computation, and the
approximate integrals need not persist far from the origin. For the
numerical illustration, we perturb the above family by taking
\begin{equation*}
    a_{2010}=-0.35, a_{3000}=0.55, a_{0111}=0.35,
\end{equation*}
with $a_{2100}=0.1$, $b_{0202}=1$ and $b_{4000}=0.05$.
The corresponding Poincaré section displays invariant curves
(Figure~\ref{fig:transition}(a)).

\emph{Generic deformation.} Another choice of the parameters,
namely
\begin{equation*}
    a_{2010}=-0.75,\quad a_{3000}=0.35,\quad a_{0111}=-0.98,
\end{equation*}
with $a_{2100}=0.1$, $b_{0202}=1$ and $b_{4000}=0.05$,
violates the conditions for the approximate first integrals.
The corresponding Poincaré section shows a large chaotic region
surrounding regular islands (Figure~\ref{fig:transition}(b)).

The families of Cases~2 and~3 behave in the same way. For Case~2, the
normal form through degree~$7$ shows that $J_1$ and $J_2$ are
approximately conserved when $a_{2010}=b_{0202}=b_{1111}=b_{2200}=0$,
and violating these conditions produces chaotic regions as well.

\begingroup
\setlength{\intextsep}{4pt}
\begin{figure}[H]
\centering
\captionsetup[subfigure]{skip=1pt}
\begin{subfigure}{0.34\textwidth}
    \centering
    \includegraphics[width=\textwidth]{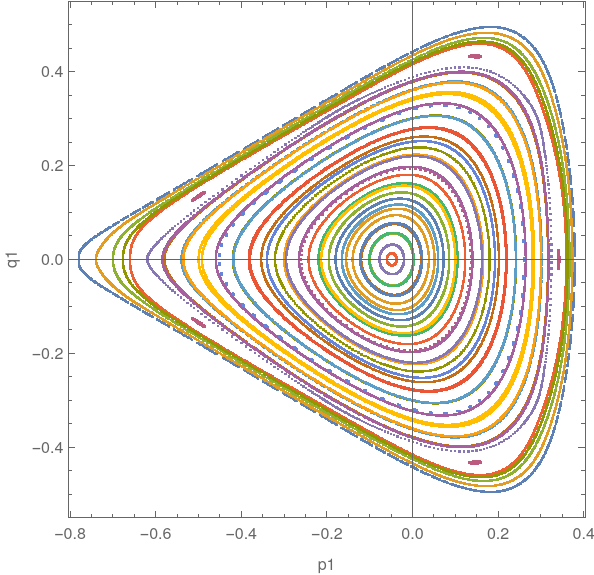}
    \caption{Regular deformation.}
\end{subfigure}
\hspace{0.04\textwidth}
\begin{subfigure}{0.34\textwidth}
    \centering
    \includegraphics[width=\textwidth]{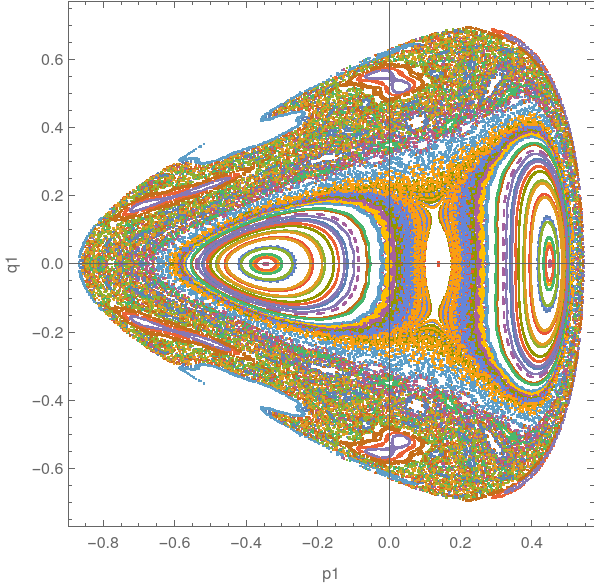}
    \caption{Generic deformation.}
\end{subfigure}
\captionsetup{width=\textwidth,skip=2pt,font=footnotesize}
\caption{Poincar\'e sections for two perturbations of Case~1
on the energy level $K=h=0.2$, with $q_2=0$ and $\dot q_2>0$.
In both cases, $a_{2100}=0.1$, $b_{0022}=b_{1111}=1$,
$b_{2200}=\frac{1}{4}$, $b_{0202}=1$ and $b_{4000}=0.05$.
(a) $a_{2010}=-0.35$, $a_{3000}=0.55$, $a_{0111}=0.35$;
(b) $a_{2010}=-0.75$, $a_{3000}=0.35$, $a_{0111}=-0.98$.}
\label{fig:transition}
\end{figure}
\endgroup

All three superintegrable families are contained in a larger
Liouville integrable family. Indeed, if
$a_{2001}=a_{2010}=b_{0202}=0$, the Hamiltonian $K$ depends
on $p_2$ and $q_2$ only through $J_2$.
Hence $\{K,J_2\}=0$, and $K$ and $J_2$ are functionally
independent first integrals in a neighborhood of the origin.
Thus certain perturbations of each of the three superintegrable
families destroy superintegrability while preserving Liouville
integrability.

\subsection{Energy and a period-doubling bifurcation}\label{subsec:bifurcation}

Changing the energy does not destroy any first integrals: if
$\{K,F\}=0$, then $F$ is conserved on every energy level. For a
perturbed system, however, increasing $h$ amplifies the effect of the
nonlinear terms.

Consider the deformation of Case~2 with
\[
a_{0111}=b_{0022}=1,\quad a_{2010}=b_{0202}=a_{3000}=a_{2100}=0.1,
\]
\[
b_{1111}=-0.1,\quad b_{2200}=0.2,\quad b_{4000}=0.05 .
\]
For this system \(K\) has no critical point other than the origin, and the motion on the energy levels considered below is bounded.

\begin{figure}[H]
\centering
\begin{subfigure}{0.32\textwidth}
    \centering
    \includegraphics[width=\textwidth]{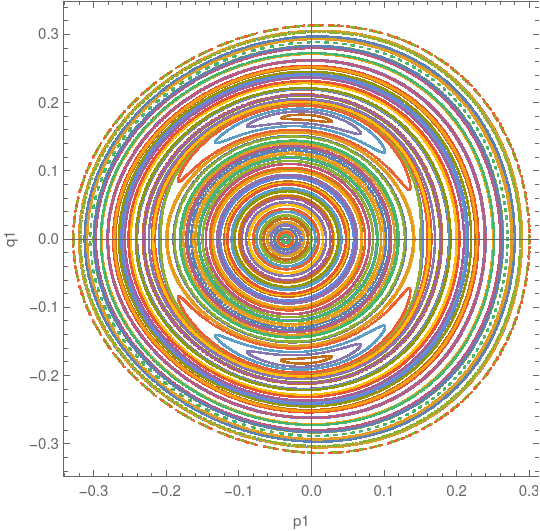}
    \caption{$h=0.05$}
\end{subfigure}
\hfill
\begin{subfigure}{0.32\textwidth}
    \centering
    \includegraphics[width=\textwidth]{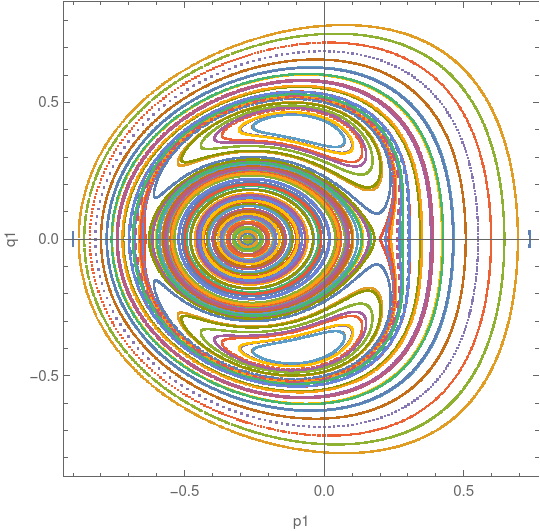}
    \caption{$h=0.35$}
\end{subfigure}
\hfill
\begin{subfigure}{0.32\textwidth}
    \centering
    \includegraphics[width=\textwidth]{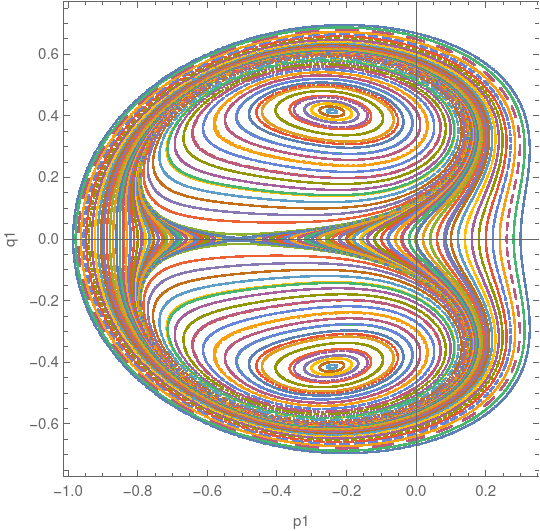}
    \caption{$h=0.6$}
\end{subfigure}

\medskip

\begin{subfigure}{0.5\textwidth}
    \centering
    \includegraphics[width=\textwidth]{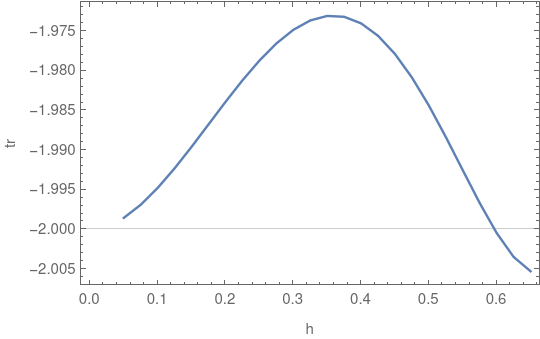}
    \caption{Trace of the linearized Poincar\'e map at the central fixed
    point as a function of $h$. The line marks the value $-2$.}
\end{subfigure}
\caption{(a)--(c) Poincar\'e sections ($q_2=0$, $\dot q_2>0$) for the
deformation of Case~2 given in Section~\ref{subsec:bifurcation}: a
central fixed point surrounded by a period-2 island chain. (d) The
central periodic orbit undergoes a subcritical period-doubling
bifurcation at $h_*\approx0.5968$. The vertical axis in (d) represents $tr(DP)$.}
\label{fig:bifurcation}
\end{figure}

Near the equilibrium the Poincar\'e map of the section $q_2=0$,
$\dot q_2>0$ is close to the rotation by $\pi$: during one oscillation of
the second oscillator, the first one performs half an oscillation. Thus
the $1:2$ resonance of the oscillators becomes a $1:2$ resonance of the
Poincar\'e map. Accordingly, the sections in
Figure~\ref{fig:bifurcation} show a central fixed point of the map, which
corresponds to a periodic orbit symmetric with respect to the reversing
involution, surrounded by a period-2 island chain. The chain consists of
an elliptic period-2 orbit, whose two points are the centres of two
islands placed symmetrically with respect to the axis $q_1=0$ and visited
alternately, and a hyperbolic period-2 orbit, whose two points lie on the
axis $q_1=0$ on both sides of the central fixed point. A period-2 point
of the map corresponds to a periodic orbit of the flow that crosses the
section twice before closing, so its period is close to twice the period
of the central orbit. For example, at $h=0.35$ the central fixed point
is at $p_1\approx-0.274$, the elliptic period-2 orbit consists of the
points $(p_1,q_1)\approx(-0.074,\pm0.409)$, and the hyperbolic one of the
points $p_1\approx-0.639$ and $p_1\approx0.198$ on the axis $q_1=0$. The
trace of the linearized second iterate of the map equals $1.968$ at the
elliptic and $2.043$ at the hyperbolic period-2 points.

The stability of the central periodic orbit is determined by the trace
of the linearized Poincar\'e map at the central fixed point, which we
computed by numerical continuation in $h$
(Figure~\ref{fig:bifurcation}(d)). As $h\to0$ the trace tends to $-2$,
the value for the rotation by $\pi$. It equals $-1.9985$ at $h=0.05$.
As $h$ increases, the trace first increases, reaching about $-1.973$
near $h=0.35$, and then decreases, crossing the value $-2$ at
$h_*\approx0.5968$. At this energy the central periodic orbit undergoes
a period-doubling bifurcation: it is elliptic for $h$ just below $h_*$
and inverse hyperbolic for $h$ just above $h_*$. The bifurcation is subcritical. As
$h\to h_*$ the two points of the hyperbolic period-2 orbit approach the
central fixed point from both sides (at $h=0.59$ they are at
$p_1\approx-0.729$ and $p_1\approx-0.215$, and the central point is at
$p_1\approx-0.502$). At $h_*$ this orbit merges with the central orbit
traversed twice and disappears. The elliptic period-2 orbit is not
involved in the bifurcation.\footnote{At $h\approx0.718$ the trace returns
above $-2$: the elliptic period-2 orbit merges with the central orbit,
which becomes elliptic again. We do not consider this range here.}
Correspondingly, at $h=0.6$ the central stable region has disappeared,
and the section is dominated by the two islands around the elliptic
period-2 orbit (Figure~\ref{fig:bifurcation}(c)).

Throughout, the sections are symmetric with respect to $q_1\mapsto-q_1$.
This is a consequence of the reversibility of \eqref{Kgen} noted in
Section~\ref{subsec:realsystems}, since the involution maps the section
$q_2=0$ to itself.

\section{Concluding remarks}

Several questions remain open. First, we have classified a ten-parameter
subfamily of the quartic Hamiltonians \eqref{Hamiltonian}. Extending the
classification to the full family requires more efficient algebraic
methods, for instance modular and parallel computation of the minimal
associated primes. Second, for the families in which $J_1$ and $J_2$ are
conserved through the computed order, it remains to decide whether the
systems are Liouville integrable. This would make the transition from
superintegrability to Liouville integrability rigorous. Third, the
non-integrability of the perturbed systems suggested by the numerical
experiments could be proved by Morales--Ramis theory, using the invariant planes of the
system to construct suitable particular solutions. Finally, the method of
Section~2 applies to any resonant equilibrium with
$\operatorname{rank}R_\lambda=n-1$. It would be interesting to apply it to
other resonances, such as $1:3$ and $2:3$, and to systems with three
degrees of freedom, where the $1:1:2$ resonance provides a natural test case.

\section*{Acknowledgments}
The authors acknowledge the support of the Slovenian
Research and Innovation Agency (core research program
P1-0306) and of the project 101183111-DSYREKI-HORIZON-MSCA-2023-SE-01
``Dynamical Systems and Reaction Kinetics Networks''.


\end{document}